\documentclass[11pt,a4paper]{amsart}
\usepackage[T1]{fontenc}
\usepackage[utf8]{inputenc}
\usepackage{lmodern,amssymb,mathtools,microtype,booktabs,enumitem,tikz}
\usepackage[margin=2.7cm]{geometry}
\usepackage[hidelinks]{hyperref}
\numberwithin{equation}{section}

\newtheorem{theorem}{Theorem}[section]
\newtheorem{lemma}[theorem]{Lemma}
\newtheorem{proposition}[theorem]{Proposition}
\newtheorem{corollary}[theorem]{Corollary}
\newtheorem{conjecture}[theorem]{Conjecture}
\theoremstyle{definition}
\newtheorem{definition}[theorem]{Definition}
\theoremstyle{remark}
\newtheorem{remark}[theorem]{Remark}

\newcommand{\R}{\mathbb{R}}
\newcommand{\cL}{\mathcal{L}}
\newcommand{\hL}{\mathfrak{h}_L}
\newcommand{\Diag}{\operatorname{Diag}}
\newcommand{\diag}{\operatorname{diag}}

\title{All Laplacian limit points}
\author{Elismar R. Oliveira}
\address{Instituto de Matem\'atica e Estat\'istica, Universidade Federal do Rio Grande do Sul, Porto Alegre, Brazil}
\email{elismar.oliveira@ufrgs.br}
\date{\today}

\hypersetup{pdftitle={All Laplacian limit points},
  pdfauthor={Elismar R. Oliveira},
  pdfsubject={MSC 2020: 05C50, 15A18},
  pdfkeywords={Laplacian matrix, spectral radius, limit points, trees, Hoffman program}}

\begin{document}

\begin{abstract}
A real number is a Laplacian limit point if it is the limit of a sequence of pairwise
distinct Laplacian spectral radii of graphs. Guo determined all of them below
$\hL=4.38297\ldots$, and Wang, Wang and Brunetti conjectured that every real number
$\sigma\ge\hL$ is a Laplacian limit point. We prove this conjecture, already for nested
sequences of trees. The proof keeps the recurrence behind Shearer's theorem for the
adjacency matrix but gives up the greedy choice of the branches. For $\mu\ge5.19$ we prove by hand that $\mu$ is
a limit point. For $\hL<\mu\le9$ we use a finite certificate, checked in exact integer arithmetic,
which also shows that linear trees suffice on this range.
\end{abstract}

\maketitle

\section{Introduction}

All graphs are finite, simple and undirected. For a graph $G$ with adjacency matrix
$A(G)$ and diagonal degree matrix $D(G)$, the Laplacian and the signless Laplacian are
\[
   L(G)=D(G)-A(G),\qquad Q(G)=D(G)+A(G),
\]
and $\rho_L(G)$, $\rho_Q(G)$ denote their largest eigenvalues.

\begin{definition}\label{def:lp}
A real number $\gamma$ is a \emph{Laplacian limit point} if there is a sequence of graphs
$(G_k)$ with pairwise distinct values $\rho_L(G_k)$ and $\rho_L(G_k)\to\gamma$. We write
$\cL_L$ for the set of Laplacian limit points, and $\cL_Q$ for the analogous set for~$Q$.
\end{definition}

The study of limit points of graph eigenvalues goes back to Hoffman \cite{Hoffman1972}, who
considered the adjacency matrix and described its limit points up to $\sqrt{2+\sqrt5}$.
Shearer \cite{Shearer1989} proved that every real number at least $\sqrt{2+\sqrt5}$ is a
limit point of adjacency spectral radii. For the Laplacian, the counterpart of Hoffman's
theorem is due to Guo \cite{Guo2008}. Let $\beta_0=1$ and, for $n\ge1$, let $\beta_n$ be the largest
positive root of
\[
   x^{n+1}-(1+x+\cdots+x^{n-1})\,(\sqrt x+1)^2 ,
\]
and put $\alpha_n=2+\beta_n^{1/2}+\beta_n^{-1/2}$. Guo proved that $4=\alpha_0<\alpha_1<\alpha_2<\cdots$ are all
the Laplacian limit points smaller than
\begin{equation}\label{eq:hL}
  \hL:=\lim_{n\to\infty}\alpha_n=2+\omega+\omega^{-1}=4.382975767\ldots,
\end{equation}
where $\omega=\frac13\bigl((19+3\sqrt{33})^{1/3}+(19-3\sqrt{33})^{1/3}+1\bigr)=1.8392\ldots$ is the tribonacci constant, the real root of $x^3-x^2-x-1$.
The counterpart of Shearer's theorem was formulated as a conjecture by J.~F.~Wang, J.~Wang and
M.~Brunetti in their survey of the Hoffman program; see also \cite{WangEtAl2025}.

\begin{conjecture}[{\cite[Conjecture~1]{WWB20}}]\label{conj:Laplacian}
For every $\sigma\ge\hL$ there is a sequence of graphs $(G_k)$ such that
$\lim_{k\to\infty}\rho_L(G_k)=\sigma$.
\end{conjecture}

Belardo, Oliveira and Trevisan \cite{BelardoOliveiraTrevisan2024} adapted Shearer's construction to the
Laplacian and discovered that it fails: there is a whole interval
$[5.3722\ldots,5.4207\ldots]$ of targets on which the caterpillars that it produces converge to
the left end of the interval. They also introduced two ideas on which the present paper builds. The first is to give up the greedy choice: in their generalized random
Shearer process \cite[Section~5]{BelardoOliveiraTrevisan2024} the branches attached along the spine are arbitrary starlike trees, as long as the outputs of the recurrence stay below a certain bound. The second is a variational technique
\cite[Section~7]{BelardoOliveiraTrevisan2024}: the target $\mu$ is replaced by $\mu-\varepsilon$, the derivatives of the outputs with respect to $\varepsilon$ satisfy a recurrence, and the radii
converge to $\mu$ if a certain sum of products along the spine is unbounded. What was missing is a way to choose the branches so that this happens for every target.

In this paper we show that such a choice always exists, so that greed is the only obstacle. We turn the variational technique into a uniform expansion criterion for finite words of moves
(Proposition~\ref{prop:exp}), and we prove that the criterion can be satisfied for every $\mu>\hL$. So Shearer's
recurrence, with non-greedy choices, reaches every target above $\hL$, and Conjecture~\ref{conj:Laplacian} follows.

To state the result we need some notation. A \emph{pendant path of length $\ell$} at a vertex $v$ is a path with
$\ell$ vertices, one end of which is joined to $v$. A \emph{linear tree} $[T_1,\dots,T_n]$ is obtained from a path
$v_1\cdots v_n$, the \emph{spine}, by attaching pendant paths at its vertices \cite{JohnsonLiWalker2014}; $T_j$ is the list of the lengths of the
paths attached at $v_j$, and $T_j=[0]$ if there are none. If all pendant paths have length one, the tree is a \emph{caterpillar}
and we write $[r_1,\dots,r_n]$, where $r_j$ is the number of leaves attached at $v_j$.

\begin{theorem}[All Laplacian limit points]\label{thm:allL}
For every $\mu>\hL$ there are trees $G_1\subset G_2\subset G_3\subset\cdots$ such
that $\rho_L(G_n)=\rho_Q(G_n)$ is strictly increasing and converges to $\mu$. Moreover:
\begin{enumerate}[label=\textup{(\alph*)}]
\item if $\hL<\mu\le4.477$, the $G_n$ can be chosen to be caterpillars
  $[2,r_2,\dots,r_n]$ with $r_j\in\{0,1\}$, hence of maximum degree three;
\item if $\hL<\mu\le9$, they can be chosen to be linear trees
  $[T_1,\dots,T_n]$ with $T_1=[1,1]$ in which every pendant path has length $1$ or~$2$;
\item if $\mu\ge9$, they can be chosen so that the branches attached to the spine are leaves and copies of
  one star $K_{1,m}$, $m=m(\mu)$, attached by its centre.
\end{enumerate}
\end{theorem}

\begin{figure}[!ht]
\centering
\resizebox{\textwidth}{!}{%
\begin{tikzpicture}[svtx/.style={circle,fill=black,inner sep=1.1pt}]
 \draw (0,0)--(13.25,0); \draw[dashed] (13.25,0)--(14.05,0);
 \draw (0,0)--(-0.18,0.5) (0,0)--(0.18,0.5) (3.18,0)--(3.18,0.5) (6.36,0)--(6.36,0.5) (12.19,0)--(12.19,0.5);
 \foreach \p in {{0,0},{-0.18,0.5},{0.18,0.5},{0.53,0},{1.06,0},{1.59,0},{2.12,0},{2.65,0},{3.18,0},{3.18,0.5},{3.71,0},{4.24,0},{4.77,0},{5.3,0},{5.83,0},{6.36,0},{6.36,0.5},{6.89,0},{7.42,0},{7.95,0},{8.48,0},{9.01,0},{9.54,0},{10.07,0},{10.6,0},{11.13,0},{11.66,0},{12.19,0},{12.19,0.5},{12.72,0},{13.25,0}} \node[svtx] at (\p){};
 \node[anchor=west] at (-0.35,1){\small Part (a), $\mu=4.4$: a caterpillar with at most one leaf at $v_2,v_3,\dots$};
 \draw (0,-2.9)--(13.3,-2.9); \draw[dashed] (13.3,-2.9)--(14.1,-2.9);
 \draw (0,-2.9)--(-0.2,-2.35) (0,-2.9)--(0.2,-2.35) (0.95,-2.9)--(0.75,-2.35) (0.95,-2.9)--(1.15,-2.35)
(2.85,-2.9)--(2.85,-2.35) (2.85,-2.35)--(2.85,-1.8) (4.75,-2.9)--(4.55,-2.35) (4.55,-2.35)--(4.55,-1.8)
(4.75,-2.9)--(4.95,-2.35) (4.95,-2.35)--(4.95,-1.8) (6.65,-2.9)--(6.65,-2.35) (6.65,-2.35)--(6.65,-1.8)
(7.6,-2.9)--(7.6,-2.35) (8.55,-2.9)--(8.55,-2.35) (9.5,-2.9)--(9.5,-2.35) (11.4,-2.9)--(11.2,-2.35)
(11.2,-2.35)--(11.2,-1.8) (11.4,-2.9)--(11.6,-2.35) (11.6,-2.35)--(11.6,-1.8) (13.3,-2.9)--(13.3,-2.35);
 \foreach \p in {{0,-2.9},{-0.2,-2.35},{0.2,-2.35},{0.95,-2.9},{0.75,-2.35},{1.15,-2.35},{1.9,-2.9},{2.85,-2.9},{2.85,-2.35},{2.85,-1.8},{3.8,-2.9},{4.75,-2.9},{4.55,-2.35},{4.55,-1.8},{4.95,-2.35},{4.95,-1.8},{5.7,-2.9},{6.65,-2.9},{6.65,-2.35},{6.65,-1.8},{7.6,-2.9},{7.6,-2.35},{8.55,-2.9},{8.55,-2.35},{9.5,-2.9},{9.5,-2.35},{10.45,-2.9},{11.4,-2.9},{11.2,-2.35},{11.2,-1.8},{11.6,-2.35},{11.6,-1.8},{12.35,-2.9},{13.3,-2.9},{13.3,-2.35}} \node[svtx] at (\p){};
 \node[anchor=west] at (-0.35,-1.3){\small Part (b), $\mu=5.4$: a linear tree with pendant paths of length $1$ and $2$};
 \draw (0,-5.85)--(13,-5.85); \draw[dashed] (13,-5.85)--(13.8,-5.85);
 \draw (0,-5.85)--(-0.2,-5.3) (0,-5.85)--(0.2,-5.3) (1,-5.85)--(0.8,-5.3) (1,-5.85)--(1.2,-5.3)
(1.2,-5.3)--(1.2,-4.75) (2,-5.85)--(1.8,-5.3) (2,-5.85)--(2.2,-5.3) (2.2,-5.3)--(2.2,-4.75) (3,-5.85)--(3,-5.3)
(4,-5.85)--(3.8,-5.3) (3.8,-5.3)--(3.8,-4.75) (4,-5.85)--(4.2,-5.3) (4.2,-5.3)--(4.2,-4.75) (5,-5.85)--(5,-5.3)
(5,-5.3)--(5,-4.75) (6,-5.85)--(5.8,-5.3) (6,-5.85)--(6.2,-5.3) (7,-5.85)--(6.8,-5.3) (7,-5.85)--(7.2,-5.3)
(8,-5.85)--(8,-5.3) (10,-5.85)--(9.8,-5.3) (10,-5.85)--(10.2,-5.3) (10.2,-5.3)--(10.2,-4.75) (11,-5.85)--(10.8,-5.3)
(11,-5.85)--(11.2,-5.3) (12,-5.85)--(12,-5.3) (13,-5.85)--(13,-5.3);
 \foreach \p in {{0,-5.85},{-0.2,-5.3},{0.2,-5.3},{1,-5.85},{0.8,-5.3},{1.2,-5.3},{1.2,-4.75},{2,-5.85},{1.8,-5.3},{2.2,-5.3},{2.2,-4.75},{3,-5.85},{3,-5.3},{4,-5.85},{3.8,-5.3},{3.8,-4.75},{4.2,-5.3},{4.2,-4.75},{5,-5.85},{5,-5.3},{5,-4.75},{6,-5.85},{5.8,-5.3},{6.2,-5.3},{7,-5.85},{6.8,-5.3},{7.2,-5.3},{8,-5.85},{8,-5.3},{9,-5.85},{10,-5.85},{9.8,-5.3},{10.2,-5.3},{10.2,-4.75},{11,-5.85},{10.8,-5.3},{11.2,-5.3},{12,-5.85},{12,-5.3},{13,-5.85},{13,-5.3}} \node[svtx] at (\p){};
 \node[anchor=west] at (-0.35,-4.25){\small Part (b), $\mu=6$: a linear tree; some vertices carry a leaf and a path of length $2$};
 \draw (0,-8.1)--(13.2,-8.1); \draw[dashed] (13.2,-8.1)--(14,-8.1);
 \draw (0,-8.1)--(-0.55,-7.5) (0,-8.1)--(0.55,-7.5) (2.2,-8.1)--(1.65,-7.5) (2.2,-8.1)--(1.925,-7.5)
(2.2,-8.1)--(2.2,-7.5) (2.2,-8.1)--(2.475,-7.5) (2.2,-8.1)--(2.75,-7.5) (2.2,-8.1)--(2.2,-8.72)
(2.2,-8.72)--(1.55,-9.22) (2.2,-8.72)--(1.767,-9.22) (2.2,-8.72)--(1.983,-9.22) (2.2,-8.72)--(2.2,-9.22)
(2.2,-8.72)--(2.417,-9.22) (2.2,-8.72)--(2.633,-9.22) (2.2,-8.72)--(2.85,-9.22) (4.4,-8.1)--(3.85,-7.5)
(4.4,-8.1)--(4.125,-7.5) (4.4,-8.1)--(4.4,-7.5) (4.4,-8.1)--(4.675,-7.5) (4.4,-8.1)--(4.95,-7.5)
(6.6,-8.1)--(6.05,-7.5) (6.6,-8.1)--(6.417,-7.5) (6.6,-8.1)--(6.783,-7.5) (6.6,-8.1)--(7.15,-7.5)
(8.8,-8.1)--(8.25,-7.5) (8.8,-8.1)--(8.617,-7.5) (8.8,-8.1)--(8.983,-7.5) (8.8,-8.1)--(9.35,-7.5)
(8.8,-8.1)--(8.8,-8.72) (8.8,-8.72)--(8.15,-9.22) (8.8,-8.72)--(8.367,-9.22) (8.8,-8.72)--(8.583,-9.22)
(8.8,-8.72)--(8.8,-9.22) (8.8,-8.72)--(9.017,-9.22) (8.8,-8.72)--(9.233,-9.22) (8.8,-8.72)--(9.45,-9.22)
(11,-8.1)--(10.45,-7.5) (11,-8.1)--(11,-7.5) (11,-8.1)--(11.55,-7.5) (11,-8.1)--(11,-8.72) (11,-8.72)--(10.35,-9.22)
(11,-8.72)--(10.567,-9.22) (11,-8.72)--(10.783,-9.22) (11,-8.72)--(11,-9.22) (11,-8.72)--(11.217,-9.22)
(11,-8.72)--(11.433,-9.22) (11,-8.72)--(11.65,-9.22) (13.2,-8.1)--(12.65,-7.5) (13.2,-8.1)--(13.017,-7.5)
(13.2,-8.1)--(13.383,-7.5) (13.2,-8.1)--(13.75,-7.5);
 \foreach \p in {{0,-8.1},{-0.55,-7.5},{0.55,-7.5},{2.2,-8.1},{1.65,-7.5},{1.925,-7.5},{2.2,-7.5},{2.475,-7.5},{2.75,-7.5},{2.2,-8.72},{1.55,-9.22},{1.767,-9.22},{1.983,-9.22},{2.2,-9.22},{2.417,-9.22},{2.633,-9.22},{2.85,-9.22},{4.4,-8.1},{3.85,-7.5},{4.125,-7.5},{4.4,-7.5},{4.675,-7.5},{4.95,-7.5},{6.6,-8.1},{6.05,-7.5},{6.417,-7.5},{6.783,-7.5},{7.15,-7.5},{8.8,-8.1},{8.25,-7.5},{8.617,-7.5},{8.983,-7.5},{9.35,-7.5},{8.8,-8.72},{8.15,-9.22},{8.367,-9.22},{8.583,-9.22},{8.8,-9.22},{9.017,-9.22},{9.233,-9.22},{9.45,-9.22},{11,-8.1},{10.45,-7.5},{11,-7.5},{11.55,-7.5},{11,-8.72},{10.35,-9.22},{10.567,-9.22},{10.783,-9.22},{11,-9.22},{11.217,-9.22},{11.433,-9.22},{11.65,-9.22},{13.2,-8.1},{12.65,-7.5},{13.017,-7.5},{13.383,-7.5},{13.75,-7.5}} \node[svtx] at (\p){};
 \node[anchor=west] at (-0.35,-7){\small Part (c), $\mu=10$: leaves and copies of the star $K_{1,7}$, attached by its centre};
\end{tikzpicture}
}
\caption{The families in parts (a), (b) and (c) of Theorem~\ref{thm:allL}; part (b) is shown for two targets. Each picture is the beginning of the sequence for the given $\mu$; the spine starts at the left with $T_1=[1,1]$ and continues to the right. Leaves and pendant paths are drawn above
the spine, copies of the star below it. The trees shown have orders $31$, $35$, $41$, $58$, and $\mu-\rho_L$ is $4.4\cdot10^{-5}$, $1.3\cdot10^{-3}$, $1.2\cdot10^{-4}$, $8.3\cdot10^{-5}$, respectively.}\label{fig:families}
\end{figure}
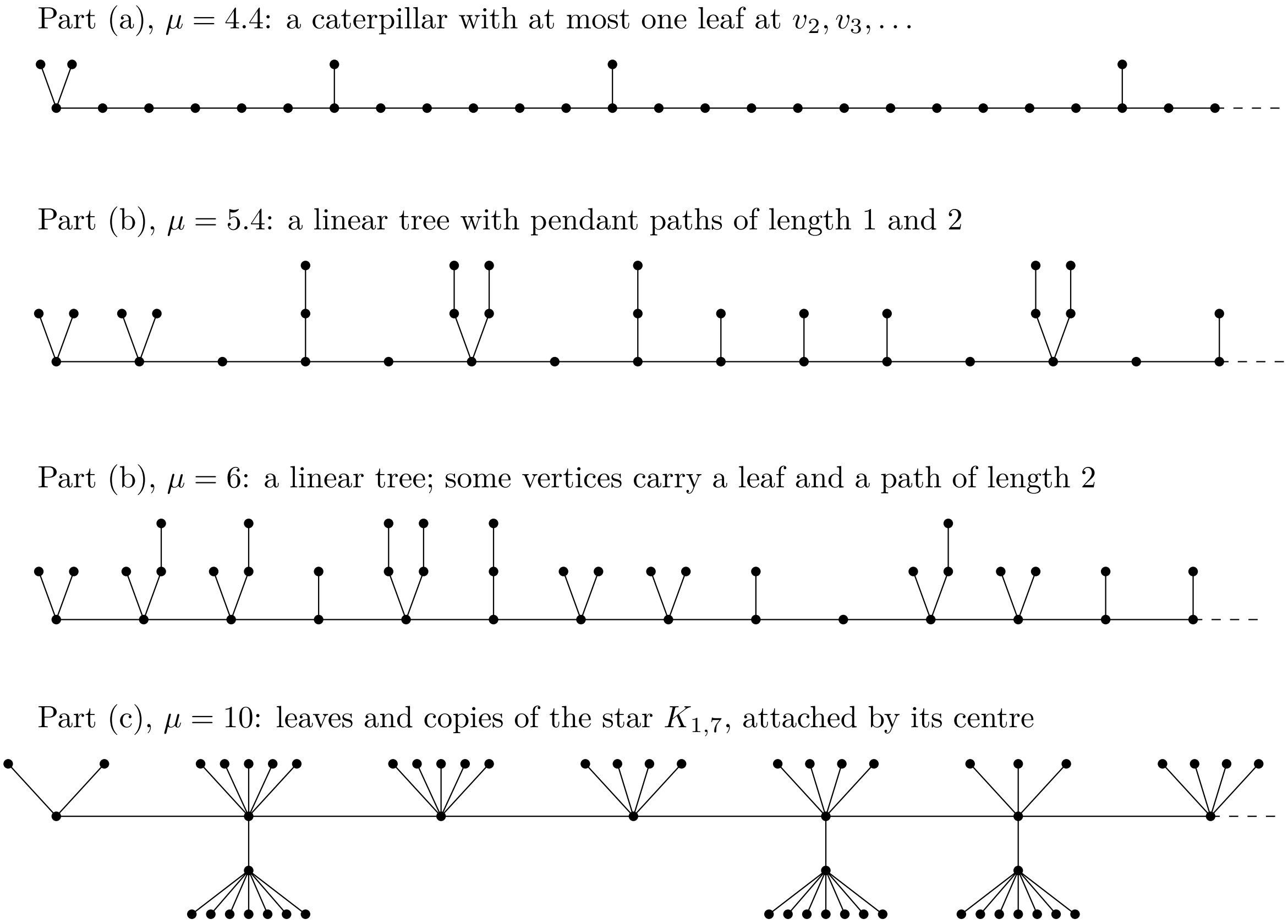

Parts (a) and (b) use the certificate of Section~\ref{sec:cert}; part (c) is proved by hand. For $5.19\le\mu\le9$ the first statement of the theorem is also proved
without the certificate, in Appendix~\ref{app:hand}, with trees that are in general not linear. So the certificate is needed only for $\hL<\mu<5.19$ and for the special form of the trees in (a) and (b).
Figure~\ref{fig:families} shows how a sequence of each kind begins.

The use of the computer is of a restricted kind, and it does not weaken the statement: no spectral radius is approximated, and no
conclusion is drawn from a sample of values of $\mu$. An analytic argument (Proposition~\ref{prop:exp}) reduces the
theorem to inequalities for explicit rational functions on a bounded region of parameters. The certificate divides this region into finitely many boxes, and
on each box the inequalities are proved for \emph{all} real points at once, by integer arithmetic with rounding in the safe direction. Section~\ref{sec:sound}
explains in detail why this proves the theorem for every real $\mu\in(\hL,9]$. 

Together with Guo's theorem, Theorem~\ref{thm:allL} gives the complete list of
Laplacian limit points.

\begin{corollary}\label{cor:set}
Conjecture~\ref{conj:Laplacian} is true, and
\[
  \cL_L=\cL_Q=\{\alpha_0<\alpha_1<\alpha_2<\cdots\}\cup[\hL,\infty).
\]
\end{corollary}

\begin{proof}
Below $\hL$ the points of $\cL_L$ are the numbers $\alpha_n$ \cite{Guo2008}, and those of $\cL_Q$ are the
same \cite{WangHuangAnBelardo2010}. Every $\mu>\hL$ belongs to both sets by Theorem~\ref{thm:allL}. The set of limit points of a subset of
$\R$ is closed, so $\hL$ belongs to both sets as well.
\end{proof}

The theorem also answers some of the questions asked at the end of \cite{BelardoOliveiraTrevisan2024}. There it was asked whether every $\mu$ in a suitable class is the supremum of the limits, not larger than $\mu$, of the
Laplacian spectral radii along increasing sequences of linear trees, and whether there are $\mu$ for which this fails. By part (b), for $\hL<\mu\le9$ the supremum equals $\mu$ and is attained, so there are no exceptions in this range. For
$\mu>9$ we know that trees suffice, but not whether linear trees do, since the star $K_{1,m}$, $m\ge2$, attached by its centre, is not allowed in a linear tree.

The paper is organized as follows. Section~\ref{sec:prelim} collects the facts on trees that we use.
Section~\ref{sec:moves} introduces positions and moves, and Section~\ref{sec:expansion} reduces the theorem to an
expansion property of the moves. This property is proved by hand for $\mu\ge9$ in Section~\ref{sec:large}. Sections~\ref{sec:norm}
and~\ref{sec:cert} treat $\hL<\mu\le9$, and the proof of Theorem~\ref{thm:allL} is completed in Section~\ref{sec:proof}.
Appendix~\ref{app:cert} describes the certificate and its verification, and Appendix~\ref{app:hand} contains the proof without the certificate for $5.19\le\mu\le9$.

\section{Preliminaries}\label{sec:prelim}

\subsection*{Bipartite graphs and growth}

\begin{lemma}\label{lem:switching}
If $G$ is bipartite, then $L(G)$ and $Q(G)$ are similar. In particular $\rho_L(T)=\rho_Q(T)$ for every tree $T$.
\end{lemma}

\begin{proof}
Let $S$ be the diagonal matrix with entries $1$ on one colour class and $-1$ on the other. Then $S=S^{-1}$, $SDS=D$ and $SAS=-A$, so $SLS=Q$.
\end{proof}

\begin{lemma}\label{lem:treegrowth}
Let $T'$ be a tree obtained from a tree $T$ by attaching at least one new vertex. Then $\rho_L(T')>\rho_L(T)$.
\end{lemma}

\begin{proof}
By Lemma~\ref{lem:switching} we may replace $L$ by $Q$, which is non-negative and has a positive Perron vector $x$ on $T$. Extend $x$ by zeros to $T'$.
At least one vertex of $T$ has a larger degree in $T'$, so the Rayleigh quotient of the extended vector for $Q(T')$ is larger than $\rho_Q(T)$.
\end{proof}

\subsection*{Eigenvalue location}

Our main tool is the algorithm \emph{Diagonalize} of Jacobs and Trevisan \cite{JacobsTrevisan2011}; see also \cite{HoppenJacobsTrevisan2022}. It is Gaussian elimination organized along
a tree, and it works for every symmetric matrix whose graph is a tree. Figure~\ref{fig:diag} recalls it for the Laplacian matrix. The vertices are processed \emph{bottom-up}, that is, every vertex comes after all its children.

\begin{figure}[ht]
\centering
\fbox{\begin{minipage}{0.88\textwidth}
\small
\textbf{Algorithm} $\Diag(L(T),x)$\\[1mm]
\textbf{Input:} a rooted tree $T$ with a bottom-up ordering $v_1,\dots,v_n$ of its vertices; a number $x\in\R$.\\
\textbf{Output:} a diagonal matrix $\diag(b_1,\dots,b_n)$ congruent to $L(T)+xI$.\\[1mm]
\hspace*{3mm} initialize $b_i:=d(v_i)+x$ for all $i$;\\
\hspace*{3mm} \textbf{for} $k=1$ \textbf{to} $n$:\\
\hspace*{9mm} \textbf{if} $v_k$ is a leaf (has no children) \textbf{then} continue;\\
\hspace*{9mm} \textbf{else if} $b_c\ne0$ for all children $v_c$ of $v_k$ \textbf{then}\\
\hspace*{15mm} $b_k:=b_k-\sum_{c}1/b_c$ \ (sum over the children of $v_k$);\\
\hspace*{9mm} \textbf{else}\\
\hspace*{15mm} select a child $v_j$ of $v_k$ with $b_j=0$;\\
\hspace*{15mm} $b_k:=-\frac12$; \ $b_j:=2$;\\
\hspace*{15mm} \textbf{if} $v_k$ has a parent $v_\ell$, remove the edge $v_kv_\ell$;\\
\hspace*{3mm} \textbf{end for}
\end{minipage}}
\caption{The algorithm Diagonalize of Jacobs and Trevisan for the Laplacian matrix of a tree. The children of a vertex are those joined to it by an edge that has not been removed. The degrees $d(v_i)$ are those of $T$ and do not change when an edge is
removed.}\label{fig:diag}
\end{figure}

Since the output is congruent to $L(T)+xI$, Sylvester's law of inertia shows that, for $x=-\mu$, the numbers of positive, negative and zero values $b_i$ are the numbers of eigenvalues of $L(T)$, with multiplicity, that are greater
than, smaller than and equal to $\mu$, respectively \cite{JacobsTrevisan2011}. For example, let $T=K_{1,2}$, rooted at its centre, and $\mu=3$. The two leaves receive $1-3=-2$, and the root receives $2-3+\frac12+\frac12=0$. So one eigenvalue is
equal to $3$ and two are smaller; indeed the eigenvalues are $0,1,3$.

We always use $x=-\mu$ and call the final value $b_v$ at a vertex $v$ its \emph{output}. As long as no output vanishes, only the first rule is used, and
\begin{equation}\label{eq:diag}
   b_v=d(v)-\mu-\sum_{c}\frac1{b_c},
\end{equation}
where the sum is over the children $c$ of $v$. This will be the case in all our applications, where the outputs are negative. They detect the spectral radius as follows.

\begin{lemma}\label{lem:location}
$\rho_L(T)<\mu$ if and only if all outputs of $\Diag(L(T),-\mu)$ are negative.
\end{lemma}

\begin{proof}
All outputs are negative if and only if all eigenvalues of $L(T)$ are smaller than $\mu$.
\end{proof}

\subsection*{The path recurrence}

Fix $\mu>4$ and write
\begin{equation}\label{eq:q}
  \mu=2+q+\frac1q=\frac{(1+q)^2}q,\qquad 0<q<1 .
\end{equation}
Then $\mu$ is a decreasing function of $q$. If $v$ has one child $c$ and a parent, \eqref{eq:diag} reads $b_v=\psi(b_c)$ with
\[
  \psi(t)=2-\mu-\frac1t .
\]
This is a rational recurrence $x_{j+1}=\alpha+\gamma/x_j$ with $\alpha=2-\mu$ and $\gamma=-1$. Recurrences of this type, and the attracting or repelling nature of their fixed points, were studied in connection with spectral graph
theory by Oliveira and Trevisan \cite{OliveiraTrevisanRecurrences}; see also Sections~3.3 and~3.4 of the expanded version \cite{OliveiraTrevisanRecurrencesArXiv}, where attracting and repelling points are defined and the particular cases are described.
In our case the map $\psi$ is increasing on $(-\infty,0)$ with derivative $1/t^2$, and its fixed points are $\theta=-\frac1q$ and $\theta'=-q$. Since $\psi'(\theta)=q^2<1$ and $\psi'(\theta')=q^{-2}>1$, the point $\theta$ is
attracting and $\theta'$ is repelling, and $\psi^m(t)$ decreases to $\theta$ for $t\in(\theta,\theta')$.

A branch attached by an edge at a vertex $v$ changes the output at $v$ by $1-1/b$, where $b$ is the output at the root of the branch: the degree
of $v$ grows by one, and there is a new term in the sum \eqref{eq:diag}. For a leaf $b=1-\mu$, and the change is
\begin{equation}\label{eq:delta}
   \delta=1+\frac1{\mu-1}=1+\frac q{1+q+q^2} .
\end{equation}

\begin{lemma}\label{lem:gap}
We have $\delta<\theta'-\theta$ if and only if $q+q^2+q^3<1$, that is, if and only if $\mu>\hL$.
\end{lemma}

\begin{proof}
By \eqref{eq:delta}, $\delta=\frac{(1+q)^2}{1+q+q^2}$, and $\theta'-\theta=\frac{(1-q)(1+q)}q$. Hence
\[
   \frac{\delta}{\theta'-\theta}=\frac{q(1+q)}{(1-q)(1+q+q^2)}=\frac{q(1+q)}{1-q^3},
\]
which is smaller than $1$ exactly when $q+q^2+q^3<1$. The left side of this inequality increases with $q$ and equals $1$ at $q=\omega^{-1}$, because $\omega^3=\omega^2+\omega+1$. By
\eqref{eq:hL} and \eqref{eq:q}, $q=\omega^{-1}$ corresponds to $\mu=\hL$.
\end{proof}

\section{Positions and moves}\label{sec:moves}

Let $\mu>4$ and let $\mathcal B_\mu$ be the set
of all \emph{drifts} $d=\sum_i(1-1/b_i)$, where the sum is finite and non-empty and
$b_i<0$ is the output at the root of the $i$-th of a family of branches all of
whose outputs in $\Diag(L,-\mu)$ are negative. These are the possible contributions of
branches attached at a vertex. Since every output is at least $1-\mu$ when the outputs below it are negative, $\delta=\min\mathcal B_\mu$.

Suppose that a tree is being built along a spine $v_1,v_2,\dots$ and that the output at
$v_{j-1}$ is $S_{j-1}$, where the edge from $v_{j-1}$ to $v_j$ is counted in the degree of $v_{j-1}$. The number $P=\psi(S_{j-1})$ is the output that $v_j$ would have if no branch
were attached to it. We call it the \emph{position} at $v_j$. Attaching branches
with total drift $d$ gives $S_j=P+d$, and walking $k$ edges along the
spine leads to the next position
\begin{equation}\label{eq:move}
   M_{d,k}(P)=\psi^k(P+d),\qquad d\in\mathcal B_\mu,\ k\ge1 .
\end{equation}
We call $M_{d,k}$ a \emph{move}. It is \emph{admissible} at $P$ if $P+d\le\theta'$. Since $\psi$
is increasing on $(-\infty,0)$ and fixes $\theta<\theta'$, an admissible move maps
a position $P\ge\theta$ to a position in $[\theta,\theta']$. The derivative of a move is the product of
the factors $1/S_i^2$ over the $k$ spine vertices that it passes:
\begin{equation}\label{eq:der}
  M_{d,k}'(P)=\prod_{i=0}^{k-1}\frac1{\psi^i(P+d)^2}.
\end{equation}

A position at which at least a leaf can be attached and which is not below the attracting point lies in
\[
   I=[\,\theta,\ \theta'-\delta\,].
\]
By Lemma~\ref{lem:gap} this interval is non-degenerate exactly when $\mu>\hL$.
Shearer's greedy construction is the special case in which $d$ is always the largest
multiple of $\delta$ with $P+d<\theta'$. At a given position one has many other choices: a smaller
$d$, other branches, or walking further before the next branch.

\section{The expansion criterion}\label{sec:expansion}

\subsection*{The idea}
Before the formal statements we explain the argument informally. The perturbation of the target, the recurrence for the derivatives and the use of unbounded products come from the variational technique of
\cite[Section~7]{BelardoOliveiraTrevisan2024} for linear trees; the new ingredient is the organization in words with uniform expansion. Fix a target $\mu$ and build a spine whose outputs at $\mu$ are all negative. By Lemma~\ref{lem:location} the finite trees $G_n$ then have $\rho_L(G_n)<\mu$. The question is
whether these numbers come arbitrarily close to $\mu$ or stop at a smaller limit.

To decide this, lower the target from $\mu$ to $\mu-\varepsilon$ and keep the tree. If some output becomes non-negative, then $\rho_L(G_n)\ge\mu-\varepsilon$. So we want the outputs to be \emph{sensitive}: an arbitrarily small $\varepsilon$ should have a large
effect far along the spine. By \eqref{eq:diag} every output changes directly by $\varepsilon$, and it also inherits the change of the previous spine output through the term $-1/S_{j-1}$. To first order,
\[
   \Delta S_j\ \ge\ \varepsilon+\frac{\Delta S_{j-1}}{S_{j-1}^2},\qquad\text{so}\qquad \Delta S_j\ \ge\ \varepsilon\prod_{i=m}^{j-1}\frac1{S_i^2}\quad(m<j).
\]
A spine vertex with $|S_i|<1$ amplifies the change, and one with $|S_i|>1$ damps it. If the products are unbounded, every $\varepsilon>0$, however small, eventually pushes some output up to zero,
because the outputs never lie below $1-\mu$. Then $\rho_L(G_n)\to\mu$. The outputs are convex functions of $\varepsilon$ (Lemma~\ref{lem:convex}), so the true change is at least the first-order one, and this makes the argument rigorous.

It is not necessary that every vertex amplifies. It suffices that the vertices can be grouped into finite \emph{words} such that the product over each word is at least a fixed $\Lambda>1$. After $N$ words the
product is at least $\Lambda^N$. In terms of positions, the product over a word $W$ is the derivative $W'(P)$, see \eqref{eq:der}, which is why we speak of \emph{expansion}. To continue forever we also need that a word ends at a position from which another
word can start. This is the role of the set $J$ in Proposition~\ref{prop:exp}.

\begin{table}[ht]
\centering\small
\caption{Two spines for the target $\mu=5.4$: greedy (top) and with non-greedy choices (bottom). The products are $\prod_{i\le j}S_i^{-2}$.}\label{tab:expansion}
\renewcommand{\arraystretch}{1.15}
\setlength{\tabcolsep}{4.5pt}
\begin{tabular}{lrrrrrrrrrr}
\toprule
$j$ & $1$ & $2$ & $3$ & $4$ & $5$ & $6$ & $7$ & $8$ & $9$ & $10$\\
\midrule
$T_j$ & $[1,1,1]$ & $[1]$ & $[1]$ & $[1]$ & $[1]$ & $[1]$ & $[1]$ & $[1]$ & $[1]$ & $[1]$\\
$S_j$ & $-0.72$ & $-0.78$ & $-0.89$ & $-1.05$ & $-1.22$ & $-1.35$ & $-1.43$ & $-1.48$ & $-1.49$ & $-1.50$\\
product & $1.94$ & $3.18$ & $4.01$ & $3.63$ & $2.44$ & $1.33$ & $0.65$ & $0.30$ & $0.13$ & $0.06$\\
\midrule
$T_j$ & $[1,1]$ & $[1,1]$ & $[0]$ & $[2]$ & $[0]$ & $[2,2]$ & $[0]$ & $[2]$ & $[1]$ & $[1]$\\
$S_j$ & $-1.95$ & $-0.43$ & $-1.08$ & $-1.16$ & $-2.54$ & $-0.38$ & $-0.74$ & $-0.73$ & $-0.80$ & $-0.93$\\
product & $0.26$ & $1.42$ & $1.21$ & $0.90$ & $0.14$ & $0.99$ & $1.82$ & $3.40$ & $5.27$ & $6.13$\\
\bottomrule
\end{tabular}
\end{table}

Table~\ref{tab:expansion} shows the difference for $\mu=5.4$. The greedy rule gives the caterpillar $[3,1,1,\dots]$. Its outputs tend to $-1.5108\ldots$, so in the long run each vertex multiplies the change by about $0.44$, the products tend to zero, and the
radii converge to $5.3722\ldots<\mu$. In the second spine some vertices are left empty and some carry pendant paths of length two. Several vertices damp the change, but others amplify it more. After $15$ vertices the product is $27.1$, and
$\mu-\rho_L$ is already $1.3\cdot10^{-3}$.

\subsection*{The criterion}
The following lemma extends to arbitrary rooted trees the derivative and convexity statements of \cite[Section~7]{BelardoOliveiraTrevisan2024}.

\begin{lemma}\label{lem:convex}
Let $T$ be a rooted tree all of whose outputs in $\Diag(L(T),-(\mu-\varepsilon))$ are negative for
$0\le\varepsilon\le\varepsilon_0$. Then
every output $b(\varepsilon)$ of $\Diag(L(T),-(\mu-\varepsilon))$ is increasing and convex on
$[0,\varepsilon_0]$ with $b'\ge1$, and $b'\ge b_c'/b_c^2$ for every child $c$ of the vertex.
\end{lemma}

\begin{proof}
We use induction from the leaves to the root. The output is $d(v)-\mu+\varepsilon-\sum_c1/b_c(\varepsilon)$, and $t\mapsto-1/t$ is
increasing and convex on $(-\infty,0)$ with derivative $1/t^2$. So each term $-1/b_c(\varepsilon)$ is increasing and convex with derivative $b_c'/b_c^2$.
\end{proof}

\begin{proposition}[Expansion criterion]\label{prop:exp}
Let $\mu>\hL$, let $J\subseteq I$, and let $\Lambda>1$. Suppose that for every $P\in J$ one of the following holds:
\begin{enumerate}[label=\textup{(\roman*)}]
\item there is a finite non-empty composition $W$ of moves, admissible at every step when started at $P$, with
  $W(P)\in J$ and $W'(P)\ge\Lambda$;
\item there are a finite (possibly empty) composition $W$ of admissible moves and $d\in\mathcal B_\mu$ with
  $W(P)+d=\theta'$.
\end{enumerate}
Suppose also that some finite tree with a spine $v_1\cdots v_{j_0}$, all of whose outputs at $\mu$ are negative and at most $\theta'$ on the spine, leads to a
position in $J$. Then there are trees $G_1\subset G_2\subset\cdots$ built from it with the branches used in \textup{(i)}
and \textup{(ii)}, such that $\rho_L(G_n)$ is strictly increasing and converges to $\mu$.
\end{proposition}

\begin{proof}
Start with the given tree and apply (i) again and again. If at some moment only (ii) applies, use it, so that the output
becomes exactly $\theta'$, and from then on attach nothing; the following outputs are all equal to $\theta'$. This defines an
infinite spine $v_1,v_2,\dots$ with branches and with outputs $S_j\le\theta'$. Let $G_n$ be the finite tree
with spine $v_1\cdots v_n$, rooted at $v_n$. Since $v_n$ has no parent in $G_n$, its output is $S_n-1<0$. All others are negative, so
$\rho_L(G_n)<\mu$ by Lemma~\ref{lem:location}. The radii increase strictly by Lemma~\ref{lem:treegrowth}. Let $\hat\mu\le\mu$ be their limit.

Suppose that $\hat\mu<\mu$ and choose $\varepsilon_0>0$ with $\hat\mu<\mu-\varepsilon_0<\mu$. For $n>j$ the output $S_j(\varepsilon)$ of
$\Diag(L(G_n),-(\mu-\varepsilon))$ at $v_j$ does not depend on $n$, and by Lemma~\ref{lem:location} all outputs are negative for $0\le\varepsilon\le\varepsilon_0$. By
Lemma~\ref{lem:convex},
\[
   0>S_j(\varepsilon_0)\ge S_j(0)+\varepsilon_0S_j'(0),\qquad
   S_j'(0)\ \ge\ \prod_{i=m}^{j-1}\frac1{S_i(0)^2}\quad(1\le m<j).
\]
Since $S_j(0)\ge1-\mu$, all these products are at most $(\mu-1)/\varepsilon_0$. But by \eqref{eq:der} the product over
the spine vertices passed by $N$ consecutive words $W$ is at least $\Lambda^N$, and in case (ii) the factors are eventually
equal to $\theta'^{-2}=q^{-2}>1$. In both cases the products are unbounded, a contradiction.
\end{proof}

The same estimate gives a rate. If $G_n$ contains $N$ complete words and at least two more spine vertices, then $0<\mu-\rho_L(G_n)\le(\mu-1)\Lambda^{-N}$.

A starting tree is always available.

\begin{lemma}\label{lem:start}
Let $\mu>\hL$. The spine outputs of $[[1,1],[0],[0],\dots]$ satisfy $\theta<S_j<\theta'$ and decrease to $\theta$. In particular they lead to positions in
$I$ arbitrarily close to $\theta$.
\end{lemma}

\begin{proof}
$S_1=1-\mu+2\delta$. Since $\mu-1=1+q+\frac1q$, the inequality $S_1>\theta$ means $2\delta>1+q$, which is clear because $\delta>1$, and
$S_1<\theta'$ means $2\delta<1+\frac1q$, that is, $q+\frac{2q^2}{1+q+q^2}<1$ by \eqref{eq:delta}. The left side increases with $q$, and
$q<0.5437$ for $\mu>\hL$, where it is smaller than $0.87$. Finally, $\psi^m(t)\downarrow\theta$ for $t\in(\theta,\theta')$.
\end{proof}

\section{Large targets: an explicit choice}\label{sec:large}

\begin{proposition}\label{prop:big}
For $\mu\ge9$ the hypotheses \textup{(i)} or \textup{(ii)} of Proposition~\ref{prop:exp} hold at every point of $J=I$ with $\Lambda=(25/24)^2$, using leaves and copies of one star attached by its centre.
\end{proposition}

\begin{proof}
Put $\kappa=\delta-1=\frac1{\mu-1}\le\frac18$. From $\frac1\kappa=1+q+\frac1q$ we get $q-\kappa=q\kappa(1+q)$, and
since $q\le0.1460$ this gives $0<q-\kappa\le0.021$. Let $\eta=\frac1{25}$.

\emph{A useful branch.} Choose an integer $m\ge0$ with $h:=\mu-1-m\delta\in[\frac{11}{10},\frac{11}{10}+\delta)$. The centre of a star $K_{1,m}$, attached by an edge, has
output $1-\mu+m\delta=-h<0$, so the star contributes $d^*=1+g$ with $g=\frac1h\in(0.449,\,0.910)$. Therefore
\begin{equation}\label{eq:gaps}
  g-\kappa\le1-q-\eta,\qquad 1+2\kappa-g\le1-q-\eta ,
\end{equation}
because $1-(q-\kappa)-\eta\ge0.939$ and $3\kappa+(q-\kappa)+\eta\le0.436$.

\emph{Choice of the drift.} Let $P\in I$ and $X=\theta'-P\ge\delta$, and write $X=j\delta+\varrho$ with an integer $j\ge1$ and $0\le\varrho<\delta$. If $\varrho\le1-q-\eta$ take
$d=j\delta$; then $X-d=\varrho$. Otherwise take $d=(j-1)\delta+d^*$; then $X-d=\varrho+\kappa-g$, which by \eqref{eq:gaps} lies in $[0,1-q-\eta]$. In both cases
$S:=P+d$ satisfies
\[
  -1+\eta\ \le\ S\ \le\ \theta'=-q .
\]
If $S=\theta'$ we are in case (ii). Otherwise $\psi^i(S)$ decreases to $\theta<\theta'-\delta$, and we let $k\ge1$ be minimal with
$\psi^k(S)\le\theta'-\delta$. Then $M_{d,k}(P)\in I$.

\emph{Expansion.} Let $S_i=\psi^i(S)$, so that $M_{d,k}'(P)=\prod_{i<k}S_i^{-2}$. If $k=1$ this is at least
$(1-\eta)^{-2}$. If $k\ge2$, then $|S_{k-1}|<q+\delta\le1.271$ by minimality, and $S_{k-1}=\psi(S_{k-2})$ gives
\[
  |S_{k-2}|=\frac1{\mu-2-|S_{k-1}|}<\frac1{5.728},\qquad
  |S_{k-2}S_{k-1}|=\frac{|S_{k-1}|}{\mu-2-|S_{k-1}|}<\frac{1.271}{5.728}<\frac14 .
\]
The remaining $|S_i|$, $i<k-2$, are smaller than $|S_{k-2}|<1$. Hence $M_{d,k}'(P)\ge16$, and (i) holds with
$\Lambda=(1-\eta)^{-2}=(25/24)^2$.
\end{proof}

\section{The normalized dynamics}\label{sec:norm}

For $\mu\le9$ we normalize. Put $r=q^2$ and
\[
   z(P)=\frac{\theta'-P}{\theta'-\theta}\in[0,1],\qquad \theta'-\theta=\frac1q-q .
\]
Let $\ell_1$ and $\ell_2$ be the drifts of a leaf and of a pendant path of length two, divided by $\theta'-\theta$:
\begin{equation}\label{eq:ell}
  \ell_1=\frac{q(1+q)}{1-q^3},\qquad \ell_2=\frac q{1-q}-\frac{q^5}{1-q^5}.
\end{equation}
Both increase with $q$, and $\ell_1<1$ means $\mu>\hL$ (Lemma~\ref{lem:gap}). The
interval $I$ becomes $z\in[\ell_1,1]$. In the variable $z/(1-z)$ the map $\psi$ is division by $r$. So the move that attaches
$n_1$ leaves and $n_2$ pendant paths of length two and then walks $k$ edges is
\begin{equation}\label{eq:zmove}
\begin{gathered}
  u=z-n_1\ell_1-n_2\ell_2,\qquad z^+=\frac u{u+r^k(1-u)},\\
  \frac{\mathrm dz^+}{\mathrm dz}=\frac{r^k}{(u+r^k(1-u))^2}=\frac{z^+(1-z^+)}{u(1-u)},
\end{gathered}
\end{equation}
and it is admissible when $u\ge0$. If $u=0$, the output is $\theta'$ and we are in case (ii) of Proposition~\ref{prop:exp}.

\subsection*{Uniformity at \texorpdfstring{$\hL$}{hL}}

When $\mu\downarrow\hL$ the interval $I$ shrinks to a point, but after rescaling the dynamics has a limit. Put $e=1-\ell_1$ and
$z=\ell_1+eE$ with $E\in[0,1]$, so that $E=0$ is the position at which one leaf leads exactly to $\theta'$ and $E=1$ is $\theta$. For the move
with one leaf let
\begin{equation}\label{eq:K}
   K=\frac{q^{2k}\ell_1}{e^2},\qquad \xi=\frac e{\ell_1},\qquad Y=\frac E{K(1-eE)} .
\end{equation}
Then \eqref{eq:zmove} becomes
\begin{equation}\label{eq:Emove}
  E^+=\frac{Y-1}{Y+\xi},\qquad \frac{\mathrm dE^+}{\mathrm dE}=\frac{1+\xi}{(Y+\xi)^2K(1-eE)^2},
\end{equation}
and for $e=0$ it is simply $E^+=1-K/E$. Changing $k$ by one multiplies $K$ by $r$. As $\mu\downarrow\hL$ the numbers $K$ run through all residues modulo
powers of $r$, so near $\hL$ we treat $K\in(r,1]$ as an \emph{independent} parameter; then
$(K,E,e)$ ranges over a bounded box.

\subsection*{Two closing rules}

Close to $\theta'$ infinitely many values of $k$ are needed. This part is done by hand.

\begin{lemma}\label{lem:rules}
Let $\hL<\mu\le 9.05$.
\begin{enumerate}[label=\textup{(\alph*)}]
\item Let $0<u\le\bar u<\ell_1$ after the branches have been attached. There is $k\ge1$ with
  $z^+\in[\ell_1,z_1]$, $z_1=\frac{\ell_1}{\ell_1+r(1-\ell_1)}$, and the move has derivative at least
  $\min\{\ell_1(1-\ell_1),z_1(1-z_1)\}/\bar u$.
\item Let $e<\frac16$, $r<\frac3{10}$ and $0<E\le\bar E<\frac7{25}$. There is a move \eqref{eq:Emove} with $k\ge1$, $0\le E^+\le1-r$ and derivative at
  least $r/\bar E$.
\end{enumerate}
\end{lemma}

\begin{proof}
(a) Take $k$ minimal with $z^+\ge\ell_1$. The preceding iterate is smaller than $\ell_1$, so $z^+\le z_1$. Now use the last
expression in \eqref{eq:zmove}, the concavity of $z(1-z)$ and $u(1-u)<\bar u$.

(b) Let $Y_k$ be the value of $Y$ for the exponent $k$, so that $Y_{k+1}=Y_k/r$. We have $\ell_1/e^2>1$ and $E/(1-eE)<1$, hence $Y_0<1$. Take the smallest $k\ge1$ with $Y:=Y_k\ge1$. Then
$1\le Y<1/r$ and $0\le E^+\le\frac{1-r}{1+r\xi}\le1-r$. Since $K(1-eE)=E/Y$, \eqref{eq:Emove} shows that the derivative is at least $\frac{(1+\xi)Y}{(Y+\xi)^2E}$. For $Y\ge\xi$ this
decreases in $Y$, and $\xi<\frac15$, so it is at least $\frac{1+\xi}{(1+r\xi)^2}\cdot\frac rE\ge\frac rE$, because $2r+r^2\xi\le1$.
\end{proof}

\section{Targets up to \texorpdfstring{$9$}{9}: the certificate}\label{sec:cert}

Let $q_*=\omega^{-1}=0.54368\ldots$ be the root of $q+q^2+q^3=1$, so that $\mu>\hL$ means $q<q_*$, and note that $\mu\le9$ means $q\ge0.14589\ldots$ The
parameter region is divided into $25$ blocks of three types (Table~\ref{tab:blocks}). Each block is bisected recursively into
boxes, $144\,577$ in total, and each box carries a \emph{word}, that is, a finite composition of moves that may end with a closing rule of
Lemma~\ref{lem:rules}. The longest word has $31$ moves.

\begin{table}[ht]
\centering\small
\caption{The blocks of the certificate.}\label{tab:blocks}
\setlength{\tabcolsep}{4pt}
\renewcommand{\arraystretch}{1.25}
\begin{tabular}{clllrl}
\toprule
type & range of $2^{16}q$ & range of $\mu$ & variables & boxes & branches\\
\midrule
B & $[9500,33280]$, $11$ blocks & $[4.4770,\,9.04]$ & $(q,E)$, $0\le E\le1$ & $4\,328$ & length $1$, $2$\\
T & $[33280,35605]$, $13$ blocks & $[4.3839,\,4.4771]$ & $(q,E)$, $0\le E\le\frac{49}{64}$ & $98\,280$ & one leaf\\
A & $[35605,35632]$, $1$ block & $(\hL,\,4.3840]$ & $(q,K,E)$, $K\ge\frac{18}{64}$, $E\le\frac{49}{64}$ & $41\,969$ & one leaf\\
\bottomrule
\end{tabular}
\end{table}

\begin{proposition}[Certificate]\label{prop:cert}
Consider a box of the certificate, a point of it with $q<q_*$, and the word attached to the box. Either the word reaches an output equal to $\theta'$, or it is defined and admissible, all positions stay in $I$, the final
position lies in the range of $E$ of the block, and the derivative of the word is at least $\Lambda=1.0001$.
\end{proposition}

\begin{proof}
The verifier described in Appendix~\ref{app:cert} accepts all $144\,577$ boxes. By Lemma~\ref{lem:sound} below, this implies the statement.
\end{proof}

\subsection{Why the computation is a proof}\label{sec:sound}

Proposition~\ref{prop:cert} is a statement about infinitely many points, and the computer performs finitely many operations. The link between the two is the following lemma.

\begin{lemma}[Soundness]\label{lem:sound}
If the verifier accepts a box, then the conclusion of Proposition~\ref{prop:cert} holds at every real point of the box with $q<q_*$.
\end{lemma}

\begin{proof}
\emph{Enclosures.} The verifier represents a real quantity $x\ge0$ by two integers $x^-\le x^+$ with
\begin{equation}\label{eq:enclosure}
   x^-\le2^{80}x\le x^+ .
\end{equation}
The ends of the boxes are represented exactly, since they are obtained by bisection from multiples of $2^{-16}$ and the verifier checks that every bisection is exact. Sums and differences of integers are exact. After a
product or a quotient, $x^-$ is rounded down and $x^+$ is rounded up. So \eqref{eq:enclosure} is preserved by every operation. In particular there is no uncontrolled
rounding error.

\emph{All points of the box.} The quantities $\ell_1$, $\ell_2$, $r$ and, for type T, $K$ increase with $q$, and $e$ decreases. The new position in \eqref{eq:zmove} increases with $u$ and decreases with $r^k$, and
$u$ increases with the old position and decreases with $\ell_1$ and $\ell_2$, except at the first step, where the verifier writes $u$ in terms of $E$ and chooses the end of $\ell_1$ according to the sign of its coefficient. In \eqref{eq:Emove}, $E^+$ increases with $Y$ and decreases with $\xi$,
while $Y$ increases with $E$ and $e$ and decreases with $K$. Hence bounds that are valid on the whole box are obtained from the ends of the intervals. By induction along the word, the interval computed for
each position contains the position that belongs to \emph{every} real point $(q,E)$ or $(q,K,E)$ of the box.

\emph{The hypotheses.} The verifier tests each inequality with the unfavourable ends of the intervals: $u\ge0$ for its lower bound, the condition that the position stays in $I$ for the
lower bound of the position and the upper bound of $\ell_1$, the hypotheses of Lemma~\ref{lem:rules} for the upper bounds of $u$, $E$, $e$ and $r$, and the final condition $E\le\frac{49}{64}$ for the upper bound of $E$. For the derivative it multiplies lower
bounds of the factors in \eqref{eq:zmove} or \eqref{eq:Emove}, and of the bounds in Lemma~\ref{lem:rules}, and requires that the result exceeds $1.0001$. An inequality that holds for these ends holds at every point of
the box. If $u=0$ at a closing rule, the output is $\theta'$, which is the first alternative of the proposition. If a test fails, the box is rejected.
\end{proof}

So the acceptance of a box is a proof of finitely many inequalities, each valid on the whole box. The remaining steps from there to Theorem~\ref{thm:allL} are not computational, and we list them because each of
them removes one kind of infinity.
\begin{enumerate}
\item \emph{All real $\mu\in(\hL,9]$ are covered.} The $q$-intervals of the $25$ blocks are adjacent. The first begins at a point with $\mu>9$, and the last ends at a point beyond $q_*$. Within a block the boxes arise by repeated bisection, so
  their union is the block, and no value of $\mu$ falls between two boxes.
\item \emph{The approach to $\hL$ needs finitely many boxes.} Infinitely many exponents $k$ occur as $\mu\downarrow\hL$. In the block of type A the number $K$ is an independent variable in $[\frac{18}{64},1]$. For every
  $\mu$ of this block some exponent $k$ gives a value $K$ in this interval, and the larger exponents give $Kr^n$, so a bounded region covers all $\mu$ close to $\hL$.
\item \emph{The approach to $\theta'$ needs no boxes.} There the exponents $k$ are unbounded, and Lemma~\ref{lem:rules}, proved by hand, takes care of all of them.
\item \emph{The limit $n\to\infty$ is not computed.} The certificate shows that from every position in $J$ some word leads back to $J$ and expands by at least $\Lambda=1.0001$. This can be repeated
  indefinitely, and Proposition~\ref{prop:exp} shows that then $\rho_L(G_n)\to\mu$ exactly. The size of $\Lambda-1$ affects only the guaranteed rate of convergence.
\end{enumerate}

The computation enters the proof only through Proposition~\ref{prop:cert}. The search that produced the words was heuristic, but this has no influence on the validity: a wrong word would be rejected, and
for an accepted word it does not matter how it was found. What the reader has to trust, or to check, is that the verifier, a program of fewer than $200$ lines, does what is described
above, and that its integer operations are carried out correctly. The certificate and the verifier accompany the paper, the verification can be repeated in a few seconds, and a second verifier, with a different language, arithmetic and formulas, confirms the result
(Appendix~\ref{app:cert}). For $5.19\le\mu\le9$ Appendix~\ref{app:hand} gives, moreover, a proof that $\mu$ is a limit point without the certificate.

\section{Proof of Theorem~\ref{thm:allL}}\label{sec:proof}

The equality $\rho_L(G_n)=\rho_Q(G_n)$ is Lemma~\ref{lem:switching}. For $\mu\ge9$ combine Propositions~\ref{prop:exp} and~\ref{prop:big} with Lemma~\ref{lem:start}. Let $\hL<\mu\le9$ and let $q$ be given
by \eqref{eq:q}.

If $q$ lies in a block of type B, take $J=I$. Proposition~\ref{prop:cert} gives (i) or (ii) at every point of $J$, and
Lemma~\ref{lem:start} gives a starting tree.

If $q$ lies in a block of type T or A, take $J=\{0\le E\le\frac{49}{64}\}$. For type A note that $\ell_1/e^2>1$, so some $k\ge1$ gives
$K\in(r,1]\subset[\frac{18}{64},1]$, and the larger exponents correspond to $Kr^n$, $n\ge1$. So Proposition~\ref{prop:cert} applies with this $K$. The rule of
Lemma~\ref{lem:rules}(b) ends in $J$ because $1-r<\frac{49}{64}$ on these blocks. It remains to reach $J$ from Lemma~\ref{lem:start},
that is, from positions with $E<1$ arbitrarily close to $1$. Choose $k\ge1$ with $K\in(r,1]$. By \eqref{eq:Emove} the move with one leaf sends $E=1$ to
\[
   E^+=1-\frac K{1+eK},\qquad 0<E^+\le1-\frac r{1+er}<\frac{49}{64},
\]
since $r\ge0.2578$ and $e\le0.119$ on these blocks. By continuity the same move is admissible and ends in $J$ when $E$ is close enough to $1$.

In all cases Proposition~\ref{prop:exp} applies. The branches used are those listed in (a), (b) and (c): the starting tree is $[[1,1],[0],\dots,[0]]$, the blocks of types T and A, which
cover $\hL<\mu\le4.477$, use single leaves, and the blocks of type B use pendant paths of lengths $1$ and $2$. \qed

\begin{remark}\label{rem:independent}
For $5.19\le\mu\le9$ there is an independent argument. The proof of Proposition~\ref{prop:big} also works there if the star is replaced by one of
$13$ small trees; see Proposition~\ref{prop:519}.
\end{remark}

\section{Final remarks}

\begin{remark}\label{rem:balpha}
Belardo, Huntington, Oliveira and Trevisan \cite{BelardoHuntingtonOliveiraTrevisan} study limit points for the family
\[
  B_\alpha(G)=\alpha A(G)+(1-\alpha)L(G),\qquad \alpha\in[0,1],
\]
which contains $B_0=L$, $B_{2/3}=\frac13Q$ and $B_1=A$. They prove that for every $\alpha\neq\frac12$ a half-line consists of limit points of $B_\alpha$-spectral radii,
while $B_{1/2}=\frac12D$ has a discrete set of spectral radii. For the Laplacian they obtain the half-line $[29/5,\infty)$ by a different method, with connected bipartite graphs
that may contain cycles, and leave the range $[9/2,29/5)$ as an open problem. Theorem~\ref{thm:allL} covers this range and
extends the half-line down to its least possible onset $\hL$, with trees. In terms of the family $B_\alpha$, every $\lambda\ge\hL$ is a limit point for $B_0$ and every
$\lambda\ge\hL/3$ is a limit point for $B_{2/3}$. On the other hand, the method of \cite{BelardoHuntingtonOliveiraTrevisan} works for all $\alpha\ne\frac12$.

The two results also differ in the control of the maximum degree $\Delta$. For the Laplacian and each integer $d\ge3$, the main theorem of
\cite{BelardoHuntingtonOliveiraTrevisan} realizes every point of $[d+2\sqrt{d-1},\,2d]$ by bipartite graphs with $\Delta\le d$. In Theorem~\ref{thm:allL} the degrees are bounded as well:
the trees in part (a) have $\Delta=3$, and in general $\rho_L(G_n)<\mu$ gives $\Delta(G_n)<\mu-1$, because a tree with maximum degree $\Delta$ contains the star $K_{1,\Delta}$, whose Laplacian spectral radius is
$\Delta+1$. But trees with $\Delta\le d$ cannot replace the graphs of \cite{BelardoHuntingtonOliveiraTrevisan}, since they satisfy $\rho_L<d+2\sqrt{d-1}$. Indeed, for $\mu=d+2\sqrt{d-1}$ all outputs below
the root are at most $-\sqrt{d-1}$, by induction: a vertex with $c\le d-1$ children has output at most
$c+1-\mu+\frac c{\sqrt{d-1}}\le-\sqrt{d-1}$. If we root the tree at a leaf, the output at the root is at most $1-\mu+\frac1{\sqrt{d-1}}<0$, and Lemma~\ref{lem:location} applies.
\end{remark}

\appendix
\section{The certificate}\label{app:cert}

Three files accompany the paper:
\begin{center}
\begin{tabular}{ll}
\texttt{tree\_cover\_certificate.txt} & the $144\,577$ boxes and their words ($1.5$ MB)\\
\texttt{verify\_tree\_cover.py} & the verifier (Python, integers only)\\
\texttt{verify\_tree\_cover\_2.cpp} & a second, independent verifier (C++)
\end{tabular}
\end{center}
The SHA-256 digest of the certificate is
\begin{center}\small
\texttt{e678b24bd62935111430a19e71615ea642b4ebc00ceaabae95acea26db682395}.
\end{center}

\subsection*{Format}
Each block consists of two lines. The first one gives its type and the ends of its $q$-interval in units of $2^{-16}$; for type T it also gives
the exponent $k_0$ such that $K$ in \eqref{eq:K} is taken with $k=k_0$. The second line is the bisection tree in preorder. A letter
\texttt{q}, \texttt{k} or \texttt{e} means: bisect the variable $q$, $K$ or $E$ and treat the lower half first. A bracket \texttt{[...]} closes a box and contains
its word.
\begin{itemize}[leftmargin=1.5em]
\item Type B: the word is a list of pairs $c{:}k$, where $c=n_1+10n_2$. The pair stands for the move \eqref{eq:zmove}. If $k=0$, the word ends with the rule of
  Lemma~\ref{lem:rules}(a).
\item Types T and A: the letters \texttt{a}, \texttt{b}, \texttt{c}, \dots{} stand for the move \eqref{eq:Emove} with $K$, $Kr$, $Kr^2$, \dots, and
  a final \texttt{*} for the rule of Lemma~\ref{lem:rules}(b).
\end{itemize}
Since a box is described only by the bisections that lead to it, the boxes cover each block by construction, and no separate covering argument is needed.

\subsection*{Verification}
The first verifier represents real numbers by integers multiplied by $2^{-80}$ and rounds outward in every operation. For each box it does the
following.
\begin{enumerate}
\item It encloses $\ell_1$, $\ell_2$, $e$, $r$ and, for type T, $K$. All of them are monotone in $q$, so the ends of the $q$-interval suffice.
\item It follows the word with intervals for the position. Every map is monotone in the position, in $K$, in $r^k$ and in the drifts, so the
  enclosures of the position at each step again come from the ends. It checks that $u\ge0$ and that the position stays in $I$.
\item It multiplies lower bounds for the derivatives and checks that the product exceeds $1.0001$ and that the final position is in the
  prescribed range.
\end{enumerate}
It also checks that consecutive blocks touch, that $\mu\ge9$ at the left end, that $q+q^2+q^3\ge1$ at the right end, and that
$r\ge\frac{18}{64}$ on the block of type A. The program that found the words uses floating point and heuristics; it plays no role in the
proof.

The commands are the following. The first one computes the digest of the certificate, which has to agree with the one printed above.
\begin{verbatim}
sha256sum tree_cover_certificate.txt
python3 verify_tree_cover.py tree_cover_certificate.txt
g++ -std=c++17 -O2 -frounding-math verify_tree_cover_2.cpp -o verify2
./verify2 tree_cover_certificate.txt
\end{verbatim}

\subsection*{A second verification}
The second verifier was written separately, in another language, with double-precision intervals rounded outward by one unit in the last place, and
with other formulas: the drift of the pendant path of length two is computed from the recurrence instead of \eqref{eq:ell}, and for types T and A the
derivative is also computed from the last expression in \eqref{eq:zmove}. Where its enclosures are too wide it bisects the box further
($1\,812$ bisections). It accepts all boxes.

Unlike the first verifier, this one relies on floating-point arithmetic. Its enclosures are rigorous under the hypothesis that the type \texttt{double} follows the standard IEEE~754 and that each elementary operation is correctly rounded to nearest,
without extended precision and without optimizations that change the value of an expression, such as \texttt{-ffast-math}. Then the exact result of an operation lies between the two neighbours of the computed one. The program
checks the format, the evaluation method and the rounding mode, and stops if they are not as required. The proof of Proposition~\ref{prop:cert} uses only the first verifier.

\section{A proof without the certificate for \texorpdfstring{$5.19\le\mu\le9$}{5.19 <= mu <= 9}}\label{app:hand}

On this interval the argument of Section~\ref{sec:large} works with other small trees in place of the star. This proves the first statement of
Theorem~\ref{thm:allL} independently of the certificate. Part (b) still needs the certificate, since the trees obtained here are in general not linear. As before, $\kappa=\delta-1=\frac1{\mu-1}=\frac q{1+q+q^2}$.

\begin{proposition}\label{prop:one}
Let $\mu>\hL$ and suppose that
\begin{enumerate}[label=\textup{(\Alph*)}]
\item $q+\delta<\frac{\mu-2}2$;
\item there is a rooted tree $B$ such that, when $B$ is attached by an edge at its root, all its outputs in $\Diag(L,-\mu)$ are negative and the output
$-h$ at its root satisfies
\begin{equation}\label{eq:h}
  \frac1{1+\kappa-q}<h<\frac1{2\kappa+q}.
\end{equation}
\end{enumerate}
Then there is $\Lambda>1$ such that \textup{(i)} or \textup{(ii)} of Proposition~\ref{prop:exp} holds at every point of $J=I$, using only leaves and copies of $B$.
\end{proposition}

\begin{proof}
Attaching $B$ contributes the drift $d^*=1+g$ with $g=\frac1h$, and \eqref{eq:h} says that \eqref{eq:gaps} holds for some $\eta>0$. The choice of the drift in the
proof of Proposition~\ref{prop:big} uses only \eqref{eq:gaps}, so it can be repeated, and for $k=1$ the expansion is again at least $(1-\eta)^{-2}$. If $k\ge2$, then
$|S_{k-1}|<q+\delta$ by minimality, and $S_{k-1}=\psi(S_{k-2})$ together with (A) gives
\[
  |S_{k-2}|=\frac1{\mu-2-|S_{k-1}|}<\frac2{\mu-2}<1,\quad
  |S_{k-2}S_{k-1}|=\frac{|S_{k-1}|}{\mu-2-|S_{k-1}|}<\frac{q+\delta}{\mu-2-q-\delta}<1 .
\]
The remaining $|S_i|$, $i<k-2$, are smaller than $|S_{k-2}|$. So every move expands at least by a factor $\Lambda=\Lambda(\mu)>1$.
\end{proof}

\begin{proposition}\label{prop:519}
Let $5.19\le\mu\le9$. There is a rooted tree $B=B(\mu)$ with at most $13$ vertices as in Proposition~\ref{prop:one}. Hence $\mu$ is the limit of a strictly increasing
sequence of Laplacian spectral radii of nested trees whose branches are leaves and copies of~$B$.
\end{proposition}

\begin{proof}
The last statement follows from Propositions~\ref{prop:one} and~\ref{prop:exp} and Lemma~\ref{lem:start}.

(A) The left side decreases with $\mu$ and the right side increases; at $\mu=5.19$ they are $1.5910\ldots$ and $1.595$.

(B) We use the trees of Table~\ref{tab:branches}. At the left end of its interval each tree has only negative outputs, and by \eqref{eq:diag} the outputs decrease when $\mu$ grows, so they are negative on
the whole interval. By Lemma~\ref{lem:convex}, $h(\mu)$ increases with slope at least $1$ for a fixed tree. In
\eqref{eq:h} the lower bound decreases with $\mu$, because $q-\kappa=q\kappa(1+q)$ does. The upper bound increases with slope
\[
  \frac{2\kappa^2+q^2/(1-q^2)}{(2\kappa+q)^2}<1 .
\]
Indeed $q\le0.353$ gives $\kappa=\frac q{1+q+q^2}>\frac q2$, so the denominator is at least $4q^2$, and the numerator is at most $2q^2+1.15\,q^2$ because $\kappa<q$. Hence
it suffices to check the lower bound at the left end of each interval and the upper bound at the right end. These are the $26$ comparisons listed in the
table.
\end{proof}

\begin{table}[ht]
\centering\small
\caption{The branches $B$ for $5.19\le\mu\le9$. A rooted tree is written as the list of the subtrees at the children of its root, and $\circ$ is a single vertex. The lower
bounds of \eqref{eq:h} are rounded up, the upper bounds down, and $h$ in the unfavourable direction. A comparison holds with the printed bounds, hence with the exact ones.}\label{tab:branches}
\renewcommand{\arraystretch}{1.12}
\begin{tabular}{llcccc}
\toprule
 & & \multicolumn{2}{c}{at the left end} & \multicolumn{2}{c}{at the right end}\\
interval of $\mu$ & $B$ & $\frac1{1+\kappa-q}$ & $h$ & $h$ & $\frac1{2\kappa+q}$\\
\midrule
$[5.19,\,5.225]$ & $[[[[\circ]\,\circ]\,[\circ]]\,\circ]$ & $1.129$ & $1.139$ & $1.211$ & $1.218$\\
$[5.225,\,5.27]$ & $[[[\circ\,\circ]\,[\circ]]\,[\circ]]$ & $1.125$ & $1.132$ & $1.219$ & $1.234$\\
$[5.27,\,5.343]$ & $[[[\circ]\,\circ]\,[\circ\,\circ]]$ & $1.121$ & $1.128$ & $1.254$ & $1.261$\\
$[5.343,\,5.425]$ & $[[[\circ\,\circ]\,\circ]\,[[\circ]\,[\circ]]]$ & $1.114$ & $1.122$ & $1.279$ & $1.291$\\
$[5.425,\,5.513]$ & $[[[\circ\,\circ]\,[\circ\,\circ]]\,[[\circ\,\circ]\,\circ]]$ & $1.107$ & $1.125$ & $1.314$ & $1.323$\\
$[5.513,\,5.609]$ & $[[\circ\,\circ\,\circ]\,\circ]$ & $1.100$ & $1.112$ & $1.349$ & $1.358$\\
$[5.609,\,5.73]$ & $[[\circ\,\circ\,\circ]\,[\circ\,\circ]]$ & $1.094$ & $1.105$ & $1.384$ & $1.401$\\
$[5.73,\,6.12]$ & $[\circ\,\circ\,\circ]$ & $1.087$ & $1.095$ & $1.535$ & $1.539$\\
$[6.12,\,6.53]$ & $[[\circ\,\circ\,\circ]\,\circ\,\circ]$ & $1.069$ & $1.077$ & $1.666$ & $1.682$\\
$[6.53,\,6.76]$ & $[[[\circ\,\circ\,\circ\,\circ]\,\circ\,\circ]\,\circ\,\circ]$ & $1.055$ & $1.091$ & $1.735$ & $1.762$\\
$[6.76,\,7.3]$ & $[\circ\,\circ\,\circ\,\circ]$ & $1.049$ & $1.065$ & $1.666$ & $1.947$\\
$[7.3,\,7.82]$ & $[[\circ\,\circ\,\circ]\,\circ\,\circ\,\circ]$ & $1.039$ & $1.469$ & $2.085$ & $2.125$\\
$[7.82,\,9]$ & $[\circ\,\circ\,\circ\,\circ\,\circ]$ & $1.032$ & $1.086$ & $2.375$ & $2.525$\\
\bottomrule
\end{tabular}
\end{table}

The table was found by a computer search, but it can be checked with a pocket calculator. Its row $[5.343,5.425]$ covers the interval
$[5.3722\ldots,5.4207\ldots]$ on which the greedy caterpillars stall. Together with Proposition~\ref{prop:big} we obtain the half-line $[5.19,\infty)$ of
Laplacian limit points, realized by trees, without the certificate.

\end{document}